\documentclass[11pt,a4paper]{amsart}
\usepackage[T1]{fontenc}
\usepackage{lmodern}
\usepackage{amsmath,amssymb,amsthm}
\usepackage[a4paper,hmargin=28mm,vmargin=26mm]{geometry}
\usepackage{microtype}
\usepackage[hidelinks]{hyperref}
\newtheorem{theorem}{Theorem}
\newtheorem{lemma}[theorem]{Lemma}
\newtheorem{corollary}[theorem]{Corollary}
\theoremstyle{remark}
\newtheorem{remark}[theorem]{Remark}
\newcommand{\HC}{\mathrm{HC}}
\newcommand{\Lcal}{\mathcal L}
\newcommand{\Dcal}{\mathcal D}
\newcommand{\C}{\mathbb C}

\newcommand{\spane}{\operatorname{span}}
\newcommand{\se}{\sigma_{\mathrm e}}
\newcommand{\ran}{\operatorname{ran}}
\title[Hypercyclic subspaces]{On the criterion for hypercyclic subspaces}
\author[Anderson Barbosa]{Anderson Barbosa}
\address{Departamento de Ci\^encias Exatas e Tecnologia da Informa\c{c}\~ao,
Universidade Federal Rural do Semi-\'Arido (UFERSA), Campus Angicos,
59515-000 Angicos, Rio Grande do Norte, Brazil}
\email{anderson.barbosa@ufersa.edu.br}
\thanks{This work was supported by the National Council for
Scientific and Technological Development -- CNPq,
Brazil, under Grant No. 406457/2023-9.}
\date{}
\begin{document}
\begin{abstract}
A hypercyclic operator on a separable infinite-dimensional complex Banach space admits a hypercyclic subspace if and only if its essential spectrum intersects the closed unit disk. This result removes the Hypercyclicity Criterion from the classical spectral characterization of Gonz\'alez, Le\'on-Saavedra and Montes-Rodr\'iguez, thereby answering a longstanding question in linear dynamics. Moreover, under the same spectral condition, every hypercyclic vector belongs to a hypercyclic subspace. The proof combines compactness on finite-dimensional spaces of hypercyclic vectors with uniform estimates on the tails of a suitable basic sequence.
\end{abstract}

\maketitle

\section{Introduction}
Throughout this paper, $X$ denotes a separable infinite-dimensional complex Banach space, and $\Lcal(X)$ denotes the Banach algebra of all bounded linear operators on $X$. An operator $T\in\Lcal(X)$ is hypercyclic if there exists $u\in X$ such that the orbit
\[
\{T^n u:n\geq 0\}
\]
is dense in $X$. The set of all such vectors is denoted by $\HC(T)$. A hypercyclic subspace for $T$ is a closed infinite-dimensional linear subspace $M$ of $X$ such that $M\setminus\{0\}\subset\HC(T)$.

The existence of large linear structures in $\HC(T)$ is a classical problem in linear dynamics. The study of dense invariant manifolds of cyclic and hypercyclic vectors was developed by Godefroy and Shapiro \cite{GodefroyShapiro}. Herrero \cite{Herrero} and Bourdon \cite{Bourdon} independently showed that every hypercyclic operator on a separable Hilbert space admits a dense invariant linear manifold of hypercyclic vectors (apart from zero). Further extensions of this dense-lineability result were obtained by B\`es \cite{Bes} and Wengenroth \cite{Wengenroth}. The closed-subspace problem is substantially different: some hypercyclic operators have no hypercyclic subspace. Early positive results for composition operators were obtained by Bernal-Gonz\'alez and Montes-Rodr\'iguez \cite{BernalMontes}; sufficient conditions in Banach spaces were developed by Montes-Rodr\'iguez \cite{Montes}.

Recall that an operator $S\in\Lcal(X)$ is Fredholm if its range is closed and both its kernel and the quotient space $X/\ran S$ are finite dimensional. The essential spectrum of $T\in\Lcal(X)$ is then defined by
\[
\se(T)=\{\lambda\in\C:T-\lambda I\text{ is not Fredholm}\}.
\]
Let $\overline{\mathbb D}=\{\lambda\in\C:|\lambda|\leq1\}$. Gonz\'alez, Le\'on-Saavedra and Montes-Rodr\'iguez \cite{Gonzalez} established that a hereditarily hypercyclic operator on a complex Banach space admits a hypercyclic subspace if and only if
\begin{equation}\label{spectral}
\se(T)\cap\overline{\mathbb D}\ne\varnothing.
\end{equation}
Related results on compact perturbations of contractions appear in \cite{LeonMontes1997}, and the Hilbert space characterization under the Hypercyclicity Criterion is given in \cite[Theorem~2.1]{LeonMontes}. For an arbitrary hypercyclic operator, the existence of a hypercyclic subspace implies \eqref{spectral} (see \cite{Gonzalez,Menet}). The question is whether the converse holds without the additional dynamical assumption.

Recall that $T$ satisfies the Hypercyclicity Criterion if there are dense subsets $D_0,D_1\subset X$, a strictly increasing sequence $(n_j)$ of positive integers and maps $S_j:D_1\to X$ such that, for every $x\in D_0$ and $y\in D_1$,
\[
T^{n_j}x\to0,\qquad S_jy\to0,\qquad T^{n_j}S_jy\to y.
\]
By B\`es and Peris \cite{BesPeris}, this condition is equivalent to hereditary hypercyclicity (in the sense of \cite{Gonzalez}) and to hypercyclicity of $T\oplus T:X\oplus X\to X\oplus X$ (weak mixing).

In the concluding remark of \cite[Section~6, p.~265]{LeonMontes}, Le\'on-Saavedra and Montes-Rodr\'iguez explicitly asked whether the Hypercyclicity Criterion in their Theorem~2.1 could be replaced by hypercyclicity alone. At the time, it was not known whether these two hypotheses were equivalent. De la Rosa and Read \cite{DeLaRosa} subsequently constructed a hypercyclic operator that fails the criterion. Bayart and Matheron \cite{BayartMatheron} obtained examples on classical Banach spaces, including Hilbert space. The distinction between the two hypotheses thus became essential to the characterization problem.

Gilmore \cite[Question~7, p.~72]{Gilmore} asked for a characterization of operators admitting hypercyclic subspaces without the Hypercyclicity Criterion. L\'opez-Mart\'inez \cite[Section~7.2, Proposition~7.9]{LopezMartinez} returned to this question in 2024. For a hypercyclic operator that is not weakly mixing, he proved that \eqref{spectral} is equivalent to the existence of a recurrent subspace, that is, a closed infinite-dimensional subspace each of whose vectors $x$ satisfies $T^{n_j}x\to x$ for some strictly increasing sequence $(n_j)$ of positive integers. Under the same spectral condition, he also obtained a closed infinite-dimensional subspace on which a subsequence of the iterates converges pointwise to zero. The characterization of hypercyclic subspaces remained open. Saavedra and Stadlbauer \cite[Theorem~4.24]{Saavedra} returned to this question in 2025. Assuming that $T$ admits a recurrent subspace and that their associated family of operators is separable in the strong operator topology, they obtained an infinite-dimensional closed subspace with a Schauder basis of hypercyclic vectors and additional properties of orbit closures. The existence of such a basis leaves open whether all nonzero vectors of a closed infinite-dimensional subspace can be chosen hypercyclic.

The main result of this paper provides an affirmative answer to the question raised in \cite{LeonMontes,Gilmore,LopezMartinez}. More precisely, the spectral condition \eqref{spectral} is sufficient for the existence of a hypercyclic subspace without any additional dynamical assumption on the hypercyclic operator. Furthermore, the resulting subspace can be chosen to contain any prescribed hypercyclic vector.
\begin{theorem}\label{main}
Let $X$ be a separable infinite-dimensional complex Banach space and let $T\in\Lcal(X)$ be hypercyclic. The following conditions are equivalent:
\begin{enumerate}
\item[(i)] $T$ admits a hypercyclic subspace.
\item[(ii)] $\se(T)\cap\overline{\mathbb D}\ne\varnothing$.
\item[(iii)] Every hypercyclic vector for $T$ belongs to a hypercyclic subspace.
\end{enumerate}
\end{theorem}

Condition (iii) is a pointwise spaceability assertion: every one-dimensional subspace of $\HC(T)\cup\{0\}$ extends to an infinite-dimensional closed subspace contained in the same set. For a related result concerning sequences of differential operators on the space of entire functions, see \cite{BernalCalderon}. Another consequence of Theorem~\ref{main}, stated in the final section, is the equivalence between the existence of a hypercyclic subspace and that of a recurrent subspace for arbitrary hypercyclic operators on complex Banach spaces.

The proof of sufficiency rests on two observations. First, on each compact subset of a finite-dimensional space of hypercyclic vectors not containing zero, finitely many iterates suffice to approximate any prescribed finite collection of targets to a given accuracy. The iterate may depend on both the vector and the target. Second, the spectral condition supplies approximate eigenvectors in every closed finite-codimensional subspace. Choosing these vectors only after the relevant finite sets of iterates have been fixed yields a basic sequence whose tails are uniformly controlled along those iterates. This makes it possible to pass from finite linear combinations of hypercyclic vectors to their closed linear span.

\section{Preliminary results}
\begin{lemma}\label{dense}
Let $X$ be a separable infinite-dimensional complex Banach space, let $T\in\Lcal(X)$ be hypercyclic and let $u\in\HC(T)$. Then
\[
\Dcal_u=\{p(T)u:p\in\C[z]\}
\]
is a dense $T$-invariant linear subspace of $X$ and $\Dcal_u\setminus\{0\}\subset\HC(T)$. Moreover, $T-\lambda I$ has dense range for every $\lambda\in\C$.
\end{lemma}
\begin{proof}
Suppose that $T-\lambda I$ does not have dense range. By the Hahn--Banach theorem there exists a nonzero complex linear functional $f\in X^*$ such that $f(Tx)=\lambda f(x)$ for every $x\in X$. In particular,
\[
f(T^n u)=\lambda^n f(u)\qquad(n\geq0).
\]
The set on the right cannot be dense in $\C$: it is bounded if $|\lambda|\leq1$, and if $|\lambda|>1$ it is either $\{0\}$ or bounded away from zero. On the other hand, since $f$ is continuous and surjective, the image of the dense orbit of $u$ under $f$ is dense in $\C$. This contradiction proves the range assertion.

By the fundamental theorem of algebra, every nonconstant polynomial $p\in\C[z]$ can be written as
\[
p(z)=c\prod_{j=1}^{m}(z-\lambda_j),
\qquad c\ne0,\quad \lambda_1,\ldots,\lambda_m\in\C.
\]
Consequently,
\[
p(T)=c\prod_{j=1}^{m}(T-\lambda_j I).
\]
Each factor has dense range by the preceding argument. If $A$ and $B$ are continuous linear operators with dense range, continuity gives $A(X)\subseteq\overline{A(B(X))}$, so $AB$ also has dense range. It follows that $\overline{p(T)(X)}=X$ for every nonzero $p\in\C[z]$, including constant polynomials.

Since $p(T)$ commutes with $T$ and the orbit of $u$ is dense, continuity of $p(T)$ gives
\begin{align*}
\overline{\{T^np(T)u:n\geq0\}}
&=\overline{\{p(T)T^nu:n\geq0\}}\\
&=\overline{p(T)(X)}=X.
\end{align*}
Thus $p(T)u\in\HC(T)$ whenever $p\ne0$. Finally, $\Dcal_u$ is a linear subspace containing the orbit of $u$. For every polynomial $p$, the polynomial $z\mapsto zp(z)$ satisfies $T p(T)u=(zp)(T)u$, so $T(\Dcal_u)\subseteq\Dcal_u$. This proves density, invariance and the inclusion $\Dcal_u\setminus\{0\}\subseteq\HC(T)$.

\end{proof}

\begin{lemma}\label{approx}
Let $X$ be a separable infinite-dimensional complex Banach space, let $T\in\Lcal(X)$ be hypercyclic, let $\lambda\in\se(T)$ and fix $u\in\HC(T)$. For every closed finite-codimensional subspace $F\subset X$ and every $\varepsilon>0$, there exists $v\in\Dcal_u\cap F$ such that
\[
\|v\|=1,\qquad\|(T-\lambda I)v\|<\varepsilon.
\]
\end{lemma}
\begin{proof}
Write $S=T-\lambda I:X\to X$. If $S|_F$ were bounded below, then $S(F)$ would be closed. Choose a finite-dimensional complement $G$ of $F$ in $X$. Since
\[
\ran S=S(F)+S(G),
\]
$\ran S$ would be closed, being a finite-dimensional extension of a closed subspace. By Lemma~\ref{dense}, $\ran S$ is dense, hence equal to $X$. Furthermore, $\ker S\cap F=\{0\}$, so the quotient map $X\to X/F$ is injective on $\ker S$ and
\[
\dim\ker S\leq\dim(X/F)<\infty.
\]
This would make $S$ Fredholm, contrary to $\lambda\in\se(T)$. Thus $S|_F$ is not bounded below.

The next observation is that
\[
\overline{\Dcal_u\cap F}=F.
\]
Let $q:X\to X/F$ be the canonical quotient map. Since $\Dcal_u$ is dense in $X$, the linear subspace $q(\Dcal_u)$ is dense in the finite-dimensional space $X/F$ and hence equals $X/F$. Choose a basis $\xi_1,\ldots,\xi_d$ of $X/F$ and vectors $d_1,\ldots,d_d\in\Dcal_u$ such that $q(d_j)=\xi_j$ for each $j$. Define a continuous linear operator $R:X/F\to X$ by
\[
R\left(\sum_{j=1}^{d} a_j\xi_j\right)=\sum_{j=1}^{d}a_jd_j.
\]
Then $qR=I_{X/F}$ and $R(X/F)\subseteq\Dcal_u$. If $F=X$, the same construction is interpreted with $R=0$. The operator $P=I_X-Rq$ is a continuous projection onto $F$: indeed, $qP=0$ and $Px=x$ for every $x\in F$. Moreover, $P(\Dcal_u)\subseteq\Dcal_u\cap F$. Given $x\in F$, choose a sequence $(x_n)$ in $\Dcal_u$ converging to $x$. By continuity, $P(x_n)\to P(x)=x$, proving the density assertion.

Since $S|_F$ is not bounded below, there exists $w\in F$ such that $\|w\|=1$ and $\|Sw\|<\varepsilon/2$. Choose a sequence $(w_n)$ in $\Dcal_u\cap F$ converging to $w$. As $\|w_n\|\to1$, the vectors $v_n=w_n/\|w_n\|$ are well defined for all sufficiently large $n$ and converge to $w$. In fact,
\[
\|v_n-w\|\leq |1-\|w_n\||+\|w_n-w\|\longrightarrow0.
\]
It follows that $\|Sv_n\|\to\|Sw\|<\varepsilon/2$. Choosing a sufficiently large $n$ and setting $v=v_n$ yields the required vector.

\end{proof}

\section{Proof of the main theorem}
\begin{proof}[Proof of Theorem~\ref{main}]
The implication (iii)$\Rightarrow$(i) is immediate since $T$ is hypercyclic. The implication (i)$\Rightarrow$(ii) follows from the necessary spectral condition of Gonz\'alez, Le\'on-Saavedra and Montes-Rodr\'iguez \cite{Gonzalez}. For completeness, the following argument makes explicit why no additional dynamical hypothesis is needed for this implication. The relevant nonexistence criterion, in the Banach space setting, states that if there exist an integer $m\geq1$, a constant $c>1$ and a closed finite-codimensional subspace $F\subseteq X$ such that $\|T^m x\|\geq c\|x\|$ for every $x\in F$, then $T$ has no hypercyclic subspace; see \cite[Section~2, Corollary~2.3]{Menet} and \cite{LeonMuller}.

Suppose that $\se(T)\cap\overline{\mathbb D}=\varnothing$. Write $\pi:\Lcal(X)\to\Lcal(X)/\mathcal K(X)$ for the quotient map onto the Calkin algebra, where $\mathcal K(X)$ is the ideal of compact operators. By Atkinson's theorem and the spectral mapping theorem, $\pi(T)$ is invertible and the spectral radius of $\pi(T)^{-1}$ is less than $1$. The spectral radius formula gives an integer $m\geq1$ such that $\|\pi(T)^{-m}\|<1$. Choose $B\in\Lcal(X)$ with $\pi(B)=\pi(T)^{-m}$ and $\|B\|<1$. Then $BT^m=I+K$ for some compact operator $K$.

Choose $0<\delta<1-\|B\|$. There is a closed finite-codimensional subspace $F$ of $X$ such that $\|K|_F\|\leq\delta$. Indeed, the image of the dual unit ball under $K^*$ is totally bounded by Schauder's theorem. Choose a finite $\delta$-net $f_1,\ldots,f_s$ for this image and take $F=\bigcap_{i=1}^s\ker f_i$. For $x\in F$ and $f\in B_{X^*}$, choose $i\in\{1,\ldots,s\}$ such that $\|K^*f-f_i\|\leq\delta$. Since $f_i(x)=0$, it follows that
\[
|f(Kx)|=|(K^*f-f_i)(x)|\leq\delta\|x\|.
\]
Taking the supremum over $f\in B_{X^*}$ gives $\|Kx\|\leq\delta\|x\|$. Hence
\[
\|B\|\,\|T^m x\|\geq\|(I+K)x\|\geq(1-\delta)\|x\|\qquad(x\in F).
\]
Since $(1-\delta)/\|B\|>1$, the expansion criterion in \cite[Section~2, Corollary~2.3]{Menet} rules out a hypercyclic subspace for $T$.

It remains to prove (ii)$\Rightarrow$(iii).

Fix $\lambda\in\se(T)$ with $|\lambda|\leq1$, an arbitrary $u\in\HC(T)$ and a dense sequence $(z_r)_{r\geq1}$ in $X$. Set $\Dcal=\Dcal_u$. The proof relies on the construction of a normalized basic sequence $(e_j)_{j\geq1}$ in $\Dcal$ and finite nonempty sets $A_k\subset\{k,k+1,\ldots\}$ of approximation times.

Let $e_1=u/\|u\|$. Suppose that linearly independent unit vectors $e_1,\ldots,e_k\in\Dcal$ have been chosen, together with the finite sets $A_i$ and $\Phi_i$ for $1\leq i<k$ constructed below. Put
\[
E_k=\spane\{e_1,\ldots,e_k\},\qquad
K_k=\{v\in E_k:k^{-1}\leq\|v\|\leq k\}.
\]
The set $K_k$ is nonempty and compact, since $E_k$ is finite dimensional. Moreover, $K_k\subseteq\Dcal\setminus\{0\}$, so every vector in $K_k$ is hypercyclic by Lemma~\ref{dense}. For each $1\leq r\leq k$ and $n\geq k$, define
\[
U_{n,r}=\{v\in K_k:\|T^nv-z_r\|<k^{-1}\}.
\]
Continuity of $T^n$ implies that $U_{n,r}$ is relatively open in $K_k$. Since $X$ has no isolated points, removing finitely many terms from a dense orbit leaves a dense set. Thus
\[
K_k=\bigcup_{n\geq k}U_{n,r},\qquad r=1,\ldots,k.
\]
By compactness, for each $r\in\{1,\ldots,k\}$ there exists a finite set $A_{k,r}\subseteq\{k,k+1,\ldots\}$ such that
\[
K_k=\bigcup_{n\in A_{k,r}}U_{n,r}.
\]
Set $A_k=\bigcup_{r=1}^k A_{k,r}$. This is a finite nonempty set satisfying
\begin{equation}\label{cover}
\begin{gathered}
\text{for every }v\in K_k\text{ and }1\leq r\leq k,\text{ there exists }n\in A_k\text{ with}\\
\|T^nv-z_r\|<k^{-1}.
\end{gathered}
\end{equation}

The set $A_k$ is fixed before $e_{k+1}$ is chosen; the time $n$ in \eqref{cover} may depend on both $v$ and $r$.

Choose a finite set $\Phi_k\subset X^*$ of norm-one functionals such that
\begin{equation}\label{norming}
\|v\|\leq 2\max_{f\in\Phi_k}|f(v)|\qquad(v\in E_k).
\end{equation}
Such a set exists by the Hahn--Banach theorem and compactness of the unit sphere of $E_k$: the sets on which a given norm-one functional has modulus greater than $1/2$ form an open cover of that sphere as the functionals vary. Define the closed finite-codimensional subspace
\[
F_k=\bigcap_{i=1}^k\ \bigcap_{f\in\Phi_i}\ker f.
\]
Set
\[
B_k=\bigcup_{i=1}^k A_i,\qquad
C_k=\max\left\{1,\max_{n\in B_k}\sum_{s=0}^{n-1}\|T\|^s\right\}.
\]
By Lemma~\ref{approx}, choose $e_{k+1}\in\Dcal\cap F_k$ satisfying
\begin{equation}\label{choice}
\|e_{k+1}\|=1,\qquad
\|(T-\lambda I)e_{k+1}\|<\frac{2^{-(k+1)}}{C_k}.
\end{equation}
If $e_{k+1}$ belonged to $E_k$, then \eqref{norming} and $e_{k+1}\in F_k$ would imply $\|e_{k+1}\|\leq2\max_{f\in\Phi_k}|f(e_{k+1})|=0$, contradicting its normalization. Thus $e_{k+1}\notin E_k$, which completes the induction.

For every $n\geq1$, the telescoping identity
\[
T^n-\lambda^n I=\sum_{s=0}^{n-1}\lambda^{n-1-s}T^s(T-\lambda I)
\]
holds. Since $|\lambda|\leq1$, it follows that
\begin{align*}
\|(T^n-\lambda^n I)e_j\|
&\leq\sum_{s=0}^{n-1}|\lambda|^{n-1-s}\|T\|^s\|(T-\lambda I)e_j\|\\
&\leq\left(\sum_{s=0}^{n-1}\|T\|^s\right)\|(T-\lambda I)e_j\|.
\end{align*}
Fix $j>k$ and $n\in A_k$. Since $k\leq j-1$,
\[
A_k\subseteq\bigcup_{i=1}^{j-1}A_i=B_{j-1}.
\]
In particular, the definition of $C_{j-1}$ gives $\sum_{s=0}^{n-1}\|T\|^s\leq C_{j-1}$. Combining this with \eqref{choice} at the index $j-1$ yields
\[
\|(T^n-\lambda^n I)e_j\|
\leq C_{j-1}\|(T-\lambda I)e_j\|
< C_{j-1}\frac{2^{-j}}{C_{j-1}}=2^{-j}.
\]
Therefore,
\begin{equation}\label{tail-eigen}
\|T^ne_j-\lambda^ne_j\|\leq2^{-j}
\qquad(j>k,\ n\in A_k).
\end{equation}

Let
\[
M=\overline{\spane\{e_j:j\geq1\}}.
\]
To verify that $(e_j)$ is a Schauder basis of $M$, fix $1\leq k<m$ and scalars $a_1,\ldots,a_m$. Put $v=\sum_{j=1}^k a_je_j$ and $w=\sum_{j=k+1}^m a_je_j$. For each $j>k$, the definition of $F_{j-1}$ implies that every $f\in\Phi_k$ vanishes on $e_j$, and hence on $w$. By \eqref{norming},
\[
\|v\|\leq2\max_{f\in\Phi_k}|f(v)|
=2\max_{f\in\Phi_k}|f(v+w)|\leq2\|v+w\|.
\]
Consequently,
\begin{equation}\label{basis}
\left\|\sum_{j=1}^k a_je_j\right\|
\leq2\left\|\sum_{j=1}^m a_je_j\right\|.
\end{equation}
The partial-sum projections on the algebraic span of $(e_j)$ therefore extend uniquely to bounded operators $P_k:M\to E_k$ with $\|P_k\|\leq2$. Given $x\in M$ and $\varepsilon>0$, choose $y\in\spane\{e_j:j\geq1\}$ such that $\|x-y\|<\varepsilon/3$. Since $P_ky=y$ for every sufficiently large $k$, it follows that
\begin{align*}
\|P_kx-x\|&\leq\|P_k(x-y)\|+\|P_ky-y\|+\|y-x\|\\
&\leq3\|x-y\|<\varepsilon.
\end{align*}
Thus $P_kx\to x$. With $P_0=0$, the identities $P_kP_\ell=P_{\min\{k,\ell\}}$ extend by continuity from the algebraic span to $M$. The operator $P_j-P_{j-1}$ has range $\C e_j$, so for every $x\in M$ there are uniquely determined scalars $a_j$ such that $(P_j-P_{j-1})x=a_je_j$. Telescoping and taking limits give $x=\sum_{j=1}^{\infty}a_je_j$. Uniqueness of the expansion also follows by applying $P_j-P_{j-1}$ to any convergent expansion. Hence $(e_j)_{j\geq1}$ is a Schauder basis of $M$. Since $\|e_j\|=1$, its coefficients satisfy
\[
|a_j|=\|(P_j-P_{j-1})x\|\leq4\|x\|.
\]

For each $k\geq1$, define the closed subspace
\[
M_k=\overline{\spane\{e_j:j>k\}}\subset M.
\]
The following uniform estimate holds:
\begin{equation}\label{uniform-tail}
\sup_{n\in A_k}\|T^n|_{M_k}\|\leq 1+4\cdot 2^{-k}.
\end{equation}
Indeed, fix $n\in A_k$ and a finite sum $y=\sum_{j=k+1}^m b_je_j$. The coefficient bound from \eqref{basis} gives $|b_j|\leq4\|y\|$. Using \eqref{tail-eigen} gives
\begin{align*}
\|(T^n-\lambda^n I)y\|
&\leq\sum_{j=k+1}^m |b_j|\,\|(T^n-\lambda^n I)e_j\|\\
&\leq4\|y\|\sum_{j=k+1}^m 2^{-j}\\
&\leq4\cdot2^{-k}\|y\|.
\end{align*}
For each $n\in A_k$, continuity and density extend this inequality to every $y\in M_k$. Since $|\lambda|\leq1$, it follows that
\[
\|T^ny\|\leq |\lambda|^n\|y\|+4\cdot2^{-k}\|y\|
\leq (1+4\cdot2^{-k})\|y\|\qquad(y\in M_k).
\]
This proves \eqref{uniform-tail}.

Fix $x\in M\setminus\{0\}$ and $r\geq1$, and put $x_k=P_kx$. Since $x_k\to x\ne0$, for all sufficiently large $k$, $x_k\in K_k$ and $k\geq r$. By \eqref{cover}, choose $n_k\in A_k$ such that
\[
\|T^{n_k}x_k-z_r\|<k^{-1}.
\]
As $x-x_k\in M_k$, it follows from \eqref{uniform-tail} that
\begin{align}
\|T^{n_k}x-z_r\|&\leq\|T^{n_k}x_k-z_r\|+\|T^{n_k}(x-x_k)\|\notag\\
&\leq k^{-1}+(1+4\cdot2^{-k})\|x-x_k\|\longrightarrow0.\label{final}
\end{align}
Since $r$ was arbitrary and $(z_r)$ is dense in $X$, the orbit of $x$ is dense in $X$. This holds for every nonzero $x\in M$. The space $M$ is closed and infinite dimensional, and it contains $u=\|u\|e_1$. This proves (iii).
\end{proof}

\section{Consequences and applications}

The first consequence concerns compact perturbations of scalar multiples of the identity.

\begin{corollary}\label{compact}
Let $T\in\Lcal(X)$ be hypercyclic and suppose that $T=\lambda I+K$, where $\lambda\in\C$ and $K$ is compact. The following conditions are equivalent:
\begin{enumerate}
\item[(i)] $T$ admits a hypercyclic subspace.
\item[(ii)] $|\lambda|\leq1$.
\item[(iii)] Every hypercyclic vector for $T$ belongs to a hypercyclic subspace.
\end{enumerate}
\end{corollary}
\begin{proof}
Let $\pi$ denote the quotient map onto the Calkin algebra. Since $K$ is compact, $\pi(T)=\lambda\pi(I)$, and $\pi(I)$ is the unit of this nonzero algebra. By Atkinson's theorem, $\se(T)=\sigma(\pi(T))=\{\lambda\}$. Consequently,
\[
\se(T)\cap\overline{\mathbb D}\ne\varnothing
\quad\Longleftrightarrow\quad |\lambda|\leq1.
\]
The conclusion follows directly from Theorem~\ref{main}.
\end{proof}

In particular, a hypercyclic compact perturbation of the identity admits a hypercyclic subspace containing any prescribed hypercyclic vector, without an additional dynamical assumption. This removes the extra hypothesis in the corresponding sufficient condition in \cite{LeonMontes}.

A vector $x\in X$ is recurrent for $T$ if there is a strictly increasing sequence $(n_j)$ of positive integers such that $T^{n_j}x\to x$. A recurrent subspace is a closed infinite-dimensional linear subspace all of whose vectors are recurrent. The existence of such a subspace is equivalent to the existence of a hypercyclic subspace for weakly mixing operators by \cite[Corollary~3.5]{LopezMartinez}. Theorem~\ref{main} extends this equivalence to arbitrary hypercyclic operators in the complex setting.

\begin{corollary}\label{recurrent}
Let $T\in\Lcal(X)$ be hypercyclic. Then $T$ admits a hypercyclic subspace if and only if it admits a recurrent subspace.
\end{corollary}
\begin{proof}
Every hypercyclic vector is recurrent, since every tail of its orbit is dense. The zero vector is recurrent as well. Hence every hypercyclic subspace is a recurrent subspace.

Conversely, suppose that $T$ admits a recurrent subspace. If $T$ is weakly mixing, \cite[Corollary~3.5]{LopezMartinez} gives a hypercyclic subspace. If $T$ is not weakly mixing, \cite[Proposition~7.9]{LopezMartinez} yields $\se(T)\cap\overline{\mathbb D}\ne\varnothing$, and Theorem~\ref{main} implies that $T$ admits a hypercyclic subspace.
\end{proof}

\begin{remark}
A related problem arises when one requires an algebraic structure in addition to linearity. Costa Jr. and Rocha \cite{CostaRocha} established the existence of a dense invariant hypercyclic subalgebra for a suitable operator on every separable infinite-dimensional Fr\'echet algebra and asked about closed infinite-dimensional hypercyclic subalgebras in Banach algebras \cite[Question~1]{CostaRocha}. The present characterization concerns closed linear subspaces for a fixed operator and does not impose closure under multiplication; in particular, it does not settle that algebraic question.
\end{remark}

\section*{Disclosure of AI assistance}
Generative AI assisted the author in developing the proof strategy, formulating and checking the estimates, searching the literature, and revising the exposition.


\begin{thebibliography}{99}
\bibitem{BayartMatheron} F. Bayart and \'E. Matheron, Hypercyclic operators failing the Hypercyclicity Criterion on classical Banach spaces, \emph{J. Funct. Anal.} \textbf{250} (2007), 426--441.
\bibitem{BernalCalderon} L. Bernal-Gonz\'alez, M. C. Calder\'on-Moreno, J. L\'opez-Salazar and J. A. Prado-Bassas, Hypercyclic subspaces for sequences of finite order differential operators, \emph{J. Math. Anal. Appl.} \textbf{546} (2025), no.~1, 129257. \href{https://doi.org/10.1016/j.jmaa.2025.129257}{DOI: 10.1016/j.jmaa.2025.129257}.
\bibitem{BernalMontes} L. Bernal-Gonz\'alez and A. Montes-Rodr\'iguez, Non-finite dimensional closed vector spaces of universal functions for composition operators, \emph{J. Approx. Theory} \textbf{82} (1995), 375--391.
\bibitem{Bes} J. B\`es, Invariant manifolds of hypercyclic vectors for the real scalar case, \emph{Proc. Amer. Math. Soc.} \textbf{127} (1999), 1801--1804.
\bibitem{BesPeris} J. B\`es and A. Peris, Hereditarily hypercyclic operators, \emph{J. Funct. Anal.} \textbf{167} (1999), 94--112.
\bibitem{Bourdon} P. S. Bourdon, Invariant manifolds of hypercyclic vectors, \emph{Proc. Amer. Math. Soc.} \textbf{118} (1993), 845--847.
\bibitem{CostaRocha} F. Costa Jr. and \'A. Rocha, Existence of hypercyclic algebras in Fr\'echet algebras, \emph{Bull. Braz. Math. Soc. (N.S.)} \textbf{57} (2026), article~43, \href{https://doi.org/10.1007/s00574-026-00534-2}{doi:10.1007/s00574-026-00534-2}.
\bibitem{DeLaRosa} M. de la Rosa and C. Read, A hypercyclic operator whose direct sum $T\oplus T$ is not hypercyclic, \emph{J. Operator Theory} \textbf{61} (2009), 369--380.
\bibitem{Gilmore} C. Gilmore, Linear dynamical systems, \emph{Irish Math. Soc. Bull.} \textbf{86} (2020), 47--77.
\bibitem{GodefroyShapiro} G. Godefroy and J. H. Shapiro, Operators with dense, invariant, cyclic vector manifolds, \emph{J. Funct. Anal.} \textbf{98} (1991), 229--269.
\bibitem{Gonzalez} M. Gonz\'alez, F. Le\'on-Saavedra and A. Montes-Rodr\'iguez, Semi-Fredholm theory: hypercyclic and supercyclic subspaces, \emph{Proc. London Math. Soc.} (3) \textbf{81} (2000), 169--189. \href{https://doi.org/10.1112/S0024611500012454}{DOI: 10.1112/S0024611500012454}.
\bibitem{Herrero} D. A. Herrero, Limits of hypercyclic and supercyclic operators, \emph{J. Funct. Anal.} \textbf{99} (1991), 179--190.
\bibitem{LeonMontes1997} F. Le\'on-Saavedra and A. Montes-Rodr\'iguez, Linear structure of hypercyclic vectors, \emph{J. Funct. Anal.} \textbf{148} (1997), 524--545.
\bibitem{LeonMontes} F. Le\'on-Saavedra and A. Montes-Rodr\'iguez, Spectral theory and hypercyclic subspaces, \emph{Trans. Amer. Math. Soc.} \textbf{353} (2001), 247--267. \href{https://doi.org/10.1090/S0002-9947-00-02743-4}{DOI: 10.1090/S0002-9947-00-02743-4}.
\bibitem{LeonMuller} F. Le\'on-Saavedra and V. M\"uller, Hypercyclic sequences of operators, \emph{Studia Math.} \textbf{175} (2006), 1--18.
\bibitem{LopezMartinez} A. L\'opez-Mart\'inez, Recurrent subspaces in Banach spaces, \emph{Int. Math. Res. Not. IMRN} \textbf{2024} (2024), no.~11, 9067--9087. \href{https://doi.org/10.1093/imrn/rnad321}{DOI: 10.1093/imrn/rnad321}.
\bibitem{Menet} Q. Menet, Hypercyclic subspaces and weighted shifts, \emph{Adv. Math.} \textbf{255} (2014), 305--337.
\bibitem{Montes} A. Montes-Rodr\'iguez, Banach spaces of hypercyclic vectors, \emph{Michigan Math. J.} \textbf{43} (1996), 419--436.
\bibitem{Saavedra} M. Saavedra and M. Stadlbauer, On spaceability within linear dynamics, preprint (2025), arXiv:2509.06156.
\bibitem{Wengenroth} J. Wengenroth, Hypercyclic operators on non-locally convex spaces, \emph{Proc. Amer. Math. Soc.} \textbf{131} (2003), 1759--1761.
\end{thebibliography}
\end{document}